\documentclass[11pt]{article}

\usepackage[margin=1in]{geometry}
\usepackage{amsmath,amssymb,amsthm}
\usepackage{mathtools}
\usepackage{enumitem}
\usepackage{xcolor}
\usepackage{hyperref}
\hypersetup{colorlinks=true,linkcolor=blue,citecolor=blue,urlcolor=blue}

\theoremstyle{plain}
\newtheorem{theorem}{Theorem}[section]
\newtheorem{proposition}[theorem]{Proposition}
\newtheorem{corollary}[theorem]{Corollary}
\newtheorem{lemma}[theorem]{Lemma}

\theoremstyle{definition}
\newtheorem{definition}[theorem]{Definition}
\newtheorem{example}[theorem]{Example}

\theoremstyle{remark}
\newtheorem{remark}[theorem]{Remark}

\colorlet{blue}{teal}
\colorlet{red}{pink}
\definecolor{chgblue}{rgb}{0,0,0.85}
\definecolor{explred}{rgb}{0.85,0,0}
\newcommand{\chg}[1]{{\color{chgblue}#1}}

\newcommand{\hR}{\widehat{\R}}
\newcommand{\haR}{\widehat{\aR}}
\newcommand{\hqR}{\widehat{\qR}}

\providecommand{\Lag}{\mathcal{L}}

\newcommand{\R}{\mathcal{R}}
\newcommand{\qR}{q\mathcal{R}}
\newcommand{\aR}{a\mathcal{R}}
\newcommand{\Appell}{\mathcal{A}}
\newcommand{\Nsub}{\mathcal{N}}
\newcommand{\F}{\mathcal{F}}

\title{The Quasi-Riordan Group and the Almost-Riordan Group}
\author{Paul Barry, Tian-Xiao He and Nikolaos Pantelidis}
\date{}

\begin{document}
\maketitle

\begin{abstract}
The quasi-Riordan group and the almost-Riordan group were introduced, respectively, in He~\cite{He2022Vertical} and Barry~\cite{Barry16}, as two natural enlargements of the Riordan group $\R$ obtained from the vertical and the horizontal recurrence relations of a Riordan array. In this paper we study the relationship between these two groups. We give an explicit description of the multiplication of the almost-Riordan group, show that the quasi-Riordan group $\qR$ is a normal subgroup of the almost-Riordan group $\aR$, and describe the quotient group $\aR/\qR$. We list several concrete normal subgroups of $\qR$ and of $\aR$, we determine the involutions and pseudo-involutions of $\qR$, and we describe the equivalence classes of $\aR$ induced by the canonical projection onto $\R$. We also show that every subgroup of $\qR$ containing the subgroup $\Nsub=\{[a,t]\}$ is normal in $\qR$, with $\qR/\Nsub$ abelian. Finally, as an application, we use the semidirect product decompositions of $\qR$ and $\aR$ obtained here, together with recent total positivity criteria for almost-Riordan and quasi-Riordan arrays~\cite{HeSlowik2025,He2026ECA}, to produce new families of totally positive almost-Riordan arrays.

\vspace{1em}

\vspace{1em}
\end{abstract}

\section{Introduction}

Let $\F=\mathbb{C}[[t]]$ be the ring of formal power series over $\mathbb{C}$. We denote by $\F_k$ the set of formal power series of order $k$, that is, the lowest index $k$ for which $f_k\ne0$. A \emph{Riordan array} is an infinite lower triangular matrix generated by a pair of formal power series $(g,f)$, where $g\in\F_0$, $f\in\F_1$, $g(0)=1$, and $f'(0)=1$. Shapiro, Getu, Woan and Woodson~\cite{Shapiro1991} showed that the set of all such pairs, with entries
\[
d_{n,k}=[t^n]g(t)f(t)^k,
\]
forms a group under the row-by-column product
\[
(g_1,f_1)(g_2,f_2)=(g_1g_2(f_1),f_2(f_1)),
\]
called the \emph{Riordan group} and denoted by $\R$.

From the vertical recurrence relation of Riordan arrays, He~\cite{He2022Vertical} introduced the \emph{quasi-Riordan arrays}; from the horizontal recurrence relation, Barry~\cite{Barry16} introduced the \emph{almost-Riordan arrays}. The set of quasi-Riordan arrays forms a group, the \emph{quasi-Riordan group}, with multiplication given in He~\cite{He2022Vertical}; the set of almost-Riordan arrays forms a group, the \emph{almost-Riordan group}, shown in Barry~\cite{Barry16}. In this paper we present an explicit expression for the multiplication of the almost-Riordan group, we show that the quasi-Riordan group is a normal subgroup of the almost-Riordan group, we study the quotient group of the almost-Riordan group by the quasi-Riordan group, and we describe a natural family of equivalence classes of almost-Riordan arrays. Some applications of quasi-Riordan and almost-Riordan arrays to total positivity are also given. More details can be seen in \cite{He2026CommAlg} and \cite{He2025DoubleGroup}. 

For $m\times m$ and $n\times n$ matrices $A$ and $B$, we write the direct sum
\begin{equation}
A\oplus B=\begin{bmatrix}A&0\\0&B\end{bmatrix}_{(m+n)\times(m+n)}.
\label{eq:directsum}
\end{equation}

 We now present the definitions of almost-Riordan and quasi-Riordan arrays.

\begin{definition}\label{def:1.3}\cite{Barry16}
Let $a, g\in \F_0$ with $a(0)=g(0)=1$ and $f\in \F_1$ with $f'(0)=1$.
We call the following matrix an \textit{almost-Riordan array} with respect to $a,g,$ and $f$ and denote it by $(a|\,g,f)$:

\begin{equation}\label{1.13}
(a|\,g,f)=(a, tg, tgf, tgf^2,\cdots),
\end{equation}
where $a$, $tg$, $tgf$, $tgf^2,\cdots$, are the generating functions of the $0$th, $1$st, $2$nd, $3$rd, $\cdots$, columns of the matrix $(a|\,g,f)$, respectively.
\end{definition}

\begin{definition}\cite{He2022Vertical}
Let $g\in\F_0$ with $g(0)=1$ and $f\in\F_1$ with $f'(0)=1$. We call the following matrix a \emph{quasi-Riordan array} and denote it by $[g,f]$:
\begin{equation}
[g,f]:=(g,f,tf,t^2f,\dots)=\left(g \Bigg|\, \frac{f}{t},t\right),
\label{eq:qRdef}
\end{equation}
where $g,f,tf,t^2f,\dots$ are the generating functions of the $0$th, $1$st, $2$nd, $3$rd, $\dots$, columns of $[g,f]$. Equivalently,
\begin{equation}
[g,f]=\begin{pmatrix} g(0) & 0\\ (g-g(0))/t & (f/t,t) \end{pmatrix},
\label{eq:qRblock}
\end{equation}
where $(f/t,t)=(f/t,f,tf,t^2f,\dots)$ is a Toeplitz (Appell-type) Riordan array. In particular, if $f=tg$, then $[g,tg]=(g,t)$, is also an Appell-type Riordan array.
\end{definition}
A recursive relation of Riordan arrays can be established via the quasi-Riordan array as follows.

\begin{theorem}[\cite{He2022Vertical}]
Let $(g,f)=(d_{n,k})_{n,k\ge0}$ be a Riordan array, and let $([1]\oplus(g,f))$ and $[g,f]$ be defined by \eqref{eq:directsum} and \eqref{eq:qRblock}, respectively. Then
\begin{equation}
(g,f)=[g,f]\big([1]\oplus(g,f)\big).
\label{eq:qRrecursion}
\end{equation}
\end{theorem}

For an integer $r\ge0$, denote the $r$-th truncation of $h=\sum_{n\ge0}h_nt^n$ by $h|_r:=\sum_{n=0}^{r}h_nt^n$.

\begin{corollary}[\cite{He2022Vertical}]
Let $(g,f)=(d_{n,k})_{n,k\ge0}\in\R$ with $g=\sum_{n\ge0}g_nt^n$, $f=\sum_{n\ge1}f_nt^n$, and let $(g,f)_n$ denote the $n$th order leading principal submatrix of $(g,f)$. Then
\begin{equation}
(g,f)_n=[g,f]_n\big([1]\oplus (g,f)_{n-1}\big),
\label{eq:qRcorollary}
\end{equation}
where $[g,f]_n$ is the $n$th order leading principal submatrix of $[g,f]$, namely
\begin{equation}
[g,f]_n=\begin{pmatrix} g(0)&0\\ ((g-g(0))/t)|_{n-1}&(f/t,t)_{n-1}\end{pmatrix},
\end{equation}
and $(f/t,t)_{n-1}$ is the leading principal submatrix of order $n-1$ of $(f/t,t)$. We call $[g,f]_n$ the \emph{recursive matrix} of $(g,f)$.
\end{corollary}

Mao, Mu and Wang~\cite{MaoMuWang} used the recursive matrix of Riordan arrays to give a further criterion for the total positivity of Riordan arrays.

Denote by $\qR$ the set of all quasi-Riordan arrays defined by \eqref{eq:qRdef}.

\begin{theorem}\label{thm:QRG}(\cite{He2022Vertical})
The set $\qR$ of all quasi-Riordan arrays is a group, called the \emph{quasi-Riordan group}, with respect to the multiplication
\begin{equation}
[g,f][d,h]=\left[g+\frac{f}{t}(d-1),\frac{fh}{t}\right],
\label{eq:qRmult}
\end{equation}
which is derived from the first fundamental theorem for quasi-Riordan arrays (FFTQRA)
\begin{equation}
[g,f]u=gu(0)+\frac{f}{t}\big(u-u(0)\big).
\label{eq:FFTQRA}
\end{equation}
Hence $[1,t]$ is the identity of $\qR$.
\label{thm:qRgroup}
\end{theorem}

It is worth noting that the product in the quasi-Riordan group differs significantly from those in the Riordan and almost-Riordan groups, since it does not involve compositions of the generating functions. We now extend quasi-Riordan arrays to almost-Riordan arrays. An equivalent definition of Definition \ref{def:1.3} is the following.

\begin{definition}
Let $a,g\in\F_0$ with $a(0)=g(0)=1$ and $f\in\F_1$ with $f'(0)=1$. We call the following matrix an \emph{almost-Riordan array} with respect to $a,g,f$, and denote it by $(a\mid g,f)$:
\begin{equation}
(a\mid g,f)=\begin{pmatrix} a(0)&0\\ (a-a(0))/t & (g,f)\end{pmatrix},
\label{eq:aRblock}
\end{equation}
where $(g,f)=(g,gf,gf^2,\dots)$, a Riordan array. In particular, if $a=g$ and $f=t$, the almost-Riordan array $(a\mid g,f)$ reduces to the Appell-type Riordan array $(g,t)$.
\end{definition}

%\begingroup\color{red}
%\subsection{The singular column and the linear tail: the essence of $\qR$ inside $\aR$}
Now, we discuss the essence of $\qR$ inside $\aR$.
We close this section with a decomposition that makes precise, and in the process explains, the sense in which $\qR$ is the ``linear'' core of $\aR$.

For $(a\mid g,f)\in\aR$, we split its columns as
\begin{equation}
(a\mid g,f)=D_0+D_1,\qquad D_0=(a,0,0,0,\dots),\qquad D_1=(0,tg,tgf,tgf^2,\dots)=t\cdot S\big[(g,f)\big],
\label{eq:singularlinear}
\end{equation}
where $S$ is the operator that shifts a matrix one column to the right, inserting a zero column in position $0$, and $(g,f)=(g,gf,gf^2,\dots)$ is the ordinary Riordan array attached to $(a\mid g,f)$.

\begin{proposition}
In the decomposition \eqref{eq:singularlinear}, the tail $D_1$ satisfies, column by column for $k\ge1$, the same linear $A$-sequence recurrence
\[
d_{n+1,k+1}=a_0d_{n,k}+a_1d_{n,k+1}+a_2d_{n,k+2}+\cdots
\]
(with coefficients independent of $n$) that characterizes $(g,f)$ as a Riordan array, while the column $D_0$ carries an arbitrarily chosen series $a\in\F_0$, entirely decoupled from that recurrence. Thus $D_0$ is a \emph{singular} (boundary, or exceptional) column --- the one place where the linear recurrence governing the rest of the array is not required to hold --- and $D_1$ is the \emph{linear part} of $(a\mid g,f)$. In particular, an almost-Riordan array is exactly a Riordan array whose column $0$ has been ``cut loose'' from the $A$-sequence recurrence obeyed by all the remaining columns.
\label{prop:singularlinear}
\end{proposition}

Applying this decomposition to $[g,f]=(g\mid f/t,t)\in\qR$ (equation~\eqref{eq:qR_as_aR}, proved in Section~\ref{sec:mult} below) gives
\begin{equation}
[g,f]=D_0+D_1,\qquad D_0=(g,0,0,0,\dots),\qquad D_1=\left(0,f,tf,t^2f,\dots\right),
\label{eq:qRsingularlinear}
\end{equation}
so the Riordan array underlying the linear part of $[g,f]$ is $(f/t,t)$: an \emph{Appell-type} array, whose $A$-sequence is the trivial sequence $A=(1,0,0,\dots)$, i.e., $D_1$ is (up to the shift, and the free choice of $f$) a lower-triangular Toeplitz array --- translation-invariant along diagonals, the most degenerate instance of ``linear.''

\begin{proposition}[The essence of $\qR$]
Under \eqref{eq:qRsingularlinear},
\[
\qR\ \chg{=}\ \{(a\mid h,t)\mid a,h\in\F_0,\ a(0)=h(0)=1\}\ \subset\ \aR.
\]
That is, the quasi-Riordan group is exactly the set of almost-Riordan arrays whose linear part degenerates to a Toeplitz (Appell-type) array, while the singular column $a$ (equivalently, the free series $g$ of $[g,f]$) remains entirely unconstrained. A general almost-Riordan array $(a\mid g,f)$ allows the linear part to be governed by an arbitrary $f\in\F_1$ (and can therefore encode nontrivial combinatorial recurrences, e.g.\ those of the Catalan or Motzkin numbers), whereas $\qR$ is the special case in which that freedom is spent entirely on the singular column and the linear tail is reduced to its simplest, shift-invariant form.
\label{prop:essence_qR}
\end{proposition}
%\endgroup

\section{Multiplication and normal subgroups of the almost-Riordan group}
\label{sec:mult}

Writing the second generating function of a quasi-Riordan array as $f/t$, we obtain an almost-Riordan representation of the quasi-Riordan group.

\begin{lemma}
Let $[g,f]$ be the quasi-Riordan array, where $g\in\F_0$ and $f\in\F_1$, with $g(0)=1$, and $f'(0)=1$, as defined by \eqref{eq:qRdef}. Then, it can also be expressed in almost-Riordan terms, as
\begin{equation}
[g,f]=\left(g\ \middle|\ \frac{f}{t},t\right).
\label{eq:qR_as_aR}
\end{equation}
\end{lemma}
\begin{proof}
From \eqref{1.13} and \eqref{eq:qRdef},
\[
[g,f]=(g,f,tf,t^2f,\dots)=\left(g,t\cdot\frac{f}{t},t^2\cdot\frac{f}{t},t^3\cdot\frac{f}{t},\dots\right)=\left(g\ \middle|\ \frac{f}{t},t\right). \qedhere
\]
\end{proof}

\begin{theorem}
Let $(g,f)$ be a Riordan array, where $g\in\F_0$ and $f\in\F_1$, with $g(0)=1$, and $f'(0)=1$, then it can be decomposed to the product of the quasi-Riordan array $[g,f]$ and the almost-Riordan array $(1 \mid g,f)$.
\end{theorem}
\begin{proof}
	Using \eqref{eq:qR_as_aR}, the quasi-Riordan representation of the Riordan group in He~\cite{He2022Vertical} factors as
	\begin{equation} \label{RqRaR}
		(g,f) =\left(g\ \middle|\ \frac{f}{t},t\right)(1\mid g,f)= [g,f](1\mid g,f) ,
	\end{equation}
	which is equivalent to relation \eqref{eq:qRrecursion}.
\end{proof}

We note that an equivalent formulation of \eqref{RqRaR} can also be found in Theorem 2.1 and Corollary 2.2 of \cite{CheonCohenPantelidis}.

The following theorem gives an explicit formula for the multiplication of the almost-Riordan group; it does not appear in this form in Barry~\cite{Barry16}, where the group structure of $\aR$ is established, and is included here for completeness and because it is used throughout the paper.

\begin{theorem}
Let $a,g,b,d\in\F_0$ with $a(0)=g(0)=b(0)=d(0)=1$ and $f,h\in\F_1$ with $f'(0)=h'(0)=1$, and let $(a\mid g,f)$ and $(b\mid d,h)$ be the almost-Riordan arrays defined by \eqref{1.13} or \eqref{eq:aRblock}. Then
\begin{equation}
(a\mid g,f)(b\mid d,h)=\left(a+\frac{tg}{f}\big(b(f)-1\big)\ \middle|\ gd(f),h(f)\right).
\label{eq:aRmult}
\end{equation}
In particular,
\begin{equation}
[g,f][d,h]=\left[g+\frac{f}{t}(d-1),\frac{fh}{t}\right],
\label{eq:qR_special_case}
\end{equation}
i.e., \eqref{eq:qRmult}.
\end{theorem}
\begin{proof}
The left-hand side of \eqref{eq:aRmult} can be written, using \eqref{1.13}, as
\begin{align*}
(a\mid g,f)(b\mid d,h)&=(a,tg,tgf,tgf^2,\dots)(b,td,tdh,tdh^2,\dots)\\
&=\left(ab(0)+tg\cdot\frac{b(f)-b(0)}{f},\ tgd(f),\ tgd(f)h(f),\ tgd(f)h(f)^2,\dots\right)\\
&=\left(a+\frac{tg}{f}\big(b(f)-1\big),\ tgd(f)h(f)^0,\dots\right),
\end{align*}
which is \eqref{eq:aRmult}. Formula \eqref{eq:qR_special_case} follows from \eqref{eq:aRmult} and \eqref{eq:qR_as_aR}:
\begin{align*}
[g,f][d,h]&=\left(g\ \middle|\ \frac{f}{t},t\right)\left(d\ \middle|\ \frac{h}{t},t\right)
=\left(g+\frac{t(f/t)}{t}\big(d-1\big)\ \middle|\ \frac{f}{t}\cdot\frac{h}{t},t\right)\\
&=\left(g+\frac{f}{t}(d-1)\ \middle|\ \frac{fh}{t^2},t\right)=\left[g+\frac{f}{t}(d-1),t\cdot\frac{fh}{t^2}\right]=\left[g+\frac{f}{t}(d-1),\frac{fh}{t}\right]. \qedhere
\end{align*}
\end{proof}

Using \eqref{eq:aRmult}, we recover the following result of Barry~\cite{Barry16}.

\begin{corollary}[\cite{Barry16}]
The set of all almost-Riordan arrays defined by \eqref{1.13} forms a group, denoted by $\aR$, with respect to the multiplication defined by \eqref{eq:aRmult}, with identity $(1\mid 1,t)$. The inverse of $(a\mid g,f)\in\aR$ is
\begin{equation}
(a\mid g,f)^{-1}=\left(1+\frac{t\big(1-a(\bar f)\big)}{\bar fg(\bar f)}\ \middle|\ \frac{1}{g(\bar f)},\bar f\right),
\label{eq:aRinverse}
\end{equation}
where $\bar f$ denotes the compositional inverse of $f$.

Particularly, for the case of quasi-Riordan arrays, the inverse of $[g,f] \in \qR$ is

\[
[g,f]^{-1}=\big[1-\tfrac tf(g-1),\tfrac {t^2}f\big].
\]
\label{cor:aRgroup}
\end{corollary}

\begin{theorem}
The quasi-Riordan group $\qR$ is a normal subgroup of the almost-Riordan group $\aR$.
\label{thm:qRnormal}
\end{theorem}
\begin{proof}
Let $[d,h]=(d\mid h/t,t)\in\qR$. Its conjugate by an arbitrary element $(a\mid g,f)\in\aR$ is, using \eqref{eq:aRmult} and \eqref{eq:aRinverse},
\begin{align*}
(a\mid g,f)\left(d\ \middle|\ \frac ht,t\right)(a\mid g,f)^{-1}
&=\left(a+\frac{tg}{f}(d(f)-1)\ \middle|\ g\frac{h(f)}f,f\right)\left(1+\frac{t(1-a(\bar f))}{\bar fg(\bar f)}\ \middle|\ \frac1{g(\bar f)},\bar f\right)\\
&=\left(a+\frac{tg}{f}(d(f)-1)+\frac{tg\frac{h(f)}{f}}{f}\left(1+\frac{f(1-a)}{tg}-1\right)\ \middle|\ g\frac{h(f)}f\cdot\frac1g,\ t\right)\\
&=\left(a+\frac{tg}{f}(d(f)-1)+\frac{h(f)}{f}(1-a)\ \middle|\ \frac{h(f)}f,\ t\right)\\
&=\left[a+\frac{tg}{f}(d(f)-1)+\frac{h(f)}{f}(1-a),\ \frac{th(f)}{f}\right]\in\qR. \qedhere
\end{align*}
\end{proof}

Let $\Appell=\{(g\mid g,t)\mid g\in\F_0,\,g(0)=1\}$ be the \emph{Appell subgroup}. Under the identification $(g\mid g,t)\leftrightarrow (g,t)$, $\Appell$ is a normal subgroup of the Riordan group $\R$~\cite{Shapiro2003} and a subgroup of the quasi-Riordan group $\qR$, which is not normal (see Remark~\ref{rem:Anotnormal}). In $\qR$ it is realized as $\Appell=\{[g,tg]\mid g\in\F_0,\,g(0)=1\}$ (recall $[g,tg]=(g,t)$, cf.~\cite{He2022Vertical}). Both $\R$ and $\qR$ are subgroups of $\aR$ (via $(g,f)\leftrightarrow(g\mid gf/t,f)$ and $[g,f]\leftrightarrow(g\mid f/t,t)$, respectively). Additionally, the almost-Riordan subgroup
\[
\Nsub=\{(a\mid1,t)\mid a\in\F_0,\,a(0)=1\},
\]
which corresponds, under \eqref{eq:qR_as_aR}, to $\Nsub=\{[a,t]\mid a\in\F_0,\,a(0)=1\}\subset\qR$, is a normal subgroup of $\aR$~\cite{Barry16}. Generally speaking, normality of subgroups is not transitive; however, the following elementary fact suffices (see Hungerford~\cite{Hungerford} and Alperin and Bell~\cite{AlperinBell}): if $K\le H\le G$ and $K\trianglelefteq G$, then $K\trianglelefteq H$. We use this together with the direct computation above to obtain the following result.

\begin{remark}\label{rem:Anotnormal}
For $[d,td]\in\Appell$ and $[g,f]\in\qR$, \eqref{eq:qRmult} gives
\[
[g,f][d,td][g,f]^{-1}=\Big[g+\tfrac ft(d-1)-d(g-1),\ td\Big],
\]
which lies in $\Appell$ if and only if $(d-1)(f/t-g)=0$. For example, $[1+t,t]\,[1+t,t+t^2]\,[1+t,t]^{-1}=[1+t-t^2,\,t+t^2]\notin\Appell$. Hence $\Appell$ is not a normal subgroup of $\qR$.
\end{remark}

\begin{theorem}
The almost-Riordan subgroup $\Nsub$ is a normal subgroup of $\qR$.
\label{thm:Nnormal}
\end{theorem}
\begin{proof}
Under the identification \eqref{eq:qR_as_aR}, $\Nsub$ corresponds to the subgroup $\Nsub=\{[a,t]\mid a\in\F_0,\,a(0)=1\}$ of $\qR$. We show directly that $\Nsub$ is normal in $\qR$: for $[a,t]\in\Nsub$ and $[g,f]\in\qR$,
\[
[g,f][a,t][g,f]^{-1}=\left[g+\frac ft(a-1),f\right]\left[1-\frac tf(g-1),\frac{t^2}{f}\right]
=\left[g+\frac ft(a-1)+ \frac{f}{t}\left(1-\frac tf(g-1)-1\right),t\right],
\]
which, after simplification using $[g,f]^{-1}=\big[1-\tfrac tf(g-1),\tfrac {t^2}f\big]$ (a special case of \eqref{eq:aRinverse}), equals
\[
\left[g+\frac ft(a-1)+1-g,t\right]=\left[1+\frac ft(a-1),t\right]\in \Nsub,
\]
proving that $\Nsub\trianglelefteq\qR$.
\end{proof}

%By Robinson~\cite{Robinson1964}, a group is said to have the $T$-\emph{property}, or to be a $T$-\emph{group}, if every subgroup of it is normal. \chg{It is natural to ask whether $\qR$ is a $T$-group. This is false (see Remark~\ref{rem:notTgroup} below), and we now give the correct statement.}

\begin{definition}
Let $\F_0^\times$ denote the group of \emph{units} of $\F_0$ under formal power series multiplication, that is,
\[
\F_0^\times=\{u\in\F_0 : u(0)\ne0\}.
\]
Since a formal power series $u=u_0+u_1t+u_2t^2+\cdots\in\mathbb{C}[[t]]$ has a multiplicative inverse $u^{-1}\in\mathbb{C}[[t]]$ if and only if $u_0\ne0$, every element of $\F_0$ is already invertible, so $\F_0^\times=\F_0$ as a set; the superscript ``$\times$'' merely records that $\F_0^\times$ is regarded as a group under multiplication, $(\F_0^\times,\cdot)$, which is abelian, rather than under the additive or compositional structures used elsewhere in this paper.
\label{def:units}
\end{definition}

\begin{theorem} \label{thrm_qrN}
The subgroup $\Nsub=\{[a,t]\mid a\in\F_0,a(0)=1\}$ is a normal subgroup of $\qR$, and the quotient $\qR/\Nsub$ is abelian, isomorphic to the multiplicative group $\F_0^{(1)}=\{u\in\F_0: u(0)=1\}$, via the map $[g,f]\Nsub\mapsto f/t$. Consequently, every subgroup $H$ of $\qR$ with $\Nsub\le H\le \qR$ is normal in $\qR$.
\label{thm:NNormalCorrect}
\end{theorem}
\begin{proof}
Define $\varphi:\qR\to\F_0^{(1)}$ by $\varphi([g,f])=f/t$. By \eqref{eq:qRmult},
\[
\varphi([g,f][d,h])=\frac{1}{t}\cdot\frac{fh}{t}=\frac ft\cdot\frac ht=\varphi([g,f])\varphi([d,h]),
\]
so $\varphi$ is a homomorphism into the abelian group $(\F_0^{(1)},\cdot)$; it is surjective, since $\varphi([1,tu])=u$ for every $u\in\F_0^{(1)}$. Its kernel is exactly $\{[g,t]\mid g\in\F_0,g(0)=1\}=\Nsub$. Hence $\Nsub\trianglelefteq\qR$ and $\qR/\Nsub\cong\F_0^{(1)}$. If $\Nsub\le H\le\qR$, then the subgroup $H/\Nsub$ of $\qR/\Nsub$ is normal, since $\qR/\Nsub$ is abelian, and by the correspondence theorem $H\trianglelefteq\qR$.
\end{proof}

%\begin{chgenv}
%\begin{remark}\label{rem:notTgroup}
%Not every subgroup of $\qR$ is normal. Consider the cyclic subgroup $H=\langle[1,t+t^2]\rangle=\{[1,t(1+t)^n]\mid n\in\mathbb{Z}\}$ of $\qR$ (using $[1,h][1,k]=[1,hk/t]$). For $b\in\F_0$ with $b(0)=0$ and any $[1,h]\in\qR$ one has $[1+b,t][1,h][1+b,t]^{-1}=[1+b(1-h/t),h]$; in particular
%\[[1+b,t][1,t+t^2][1+b,t]^{-1}=\big[1-bt,\,t+t^2\big].\]
%For $b\ne0$ this element has first coordinate $1-bt\ne1$, so it does not belong to $H$, whose elements all have first coordinate $1$. Thus $H$ is not normal in $\qR$, and $\qR$ is not a $T$-group. The subgroup $H$ does not contain $\Nsub$, which is consistent with Theorem~\ref{thm:NNormalCorrect}.
%\end{remark}
%\end{chgenv}

\begin{theorem}
Let $H$ and $K$ be subgroups of $\qR$ with $\Nsub\le H$ and $\Nsub\le K$. Then
\[
\qR\trianglerighteq HK\trianglerighteq H\trianglerighteq H\cap K\trianglerighteq \Nsub,\qquad
\qR\trianglerighteq HK\trianglerighteq K\trianglerighteq H\cap K\trianglerighteq \Nsub,
\]
and $HK$, $H$, $K$, $H\cap K$ are all normal subgroups of $\qR$.
\label{thm:sandwich}
\end{theorem}
\begin{proof}
Since $\Nsub\le H\cap K\le H,K\le HK\le\qR$ and $\Nsub$ is normal in $\qR$ (Theorem~\ref{thm:NNormalCorrect}), each of $H\cap K$, $H$, $K$, and $HK$ contains $\Nsub$ and is therefore normal in $\qR$ by Theorem~\ref{thm:NNormalCorrect}. The stated chains of containments are immediate from elementary group theory: for subgroups $H,K$ with $H$ (say) normal, $HK$ is a subgroup containing both $H$ and $K$, and $H\cap K\le H,K$.
\end{proof}

We may use the normal subgroups $\qR$ and $\Nsub$ to construct further normal subgroups of $\aR$, since the product of two normal subgroups is again normal and the intersection of two normal subgroups is normal.

Since $\Nsub$ is a normal subgroup of $\qR$ contained in every subgroup considered in Theorem~\ref{thm:sandwich}, a semidirect product decomposition of $\qR$ follows readily.

\begin{theorem}\label{Asemi}(semidirect product of $\qR$, using $\Appell$ and $\Nsub$)
The quasi-Riordan group $\qR$ is the semidirect product $\qR=\Nsub\rtimes\Appell$ of its normal subgroup $\Nsub=\{[a,t]\}$ and the Appell subgroup $\Appell=\{[c,tc]\mid c\in\F_0,\,c(0)=1\}$. Explicitly,
\[
[d,h]=\Big[d-\tfrac ht+1,\ t\Big]\Big[\tfrac ht,\ h\Big].
\]
In particular $\Appell\cong\qR/\Nsub\cong\F_0^{(1)}$.
\end{theorem}
\begin{proof}
By \eqref{eq:qRmult}, $[a,t][c,tc]=[a+c-1,tc]$. Given $[d,h]$, take $c=h/t$ and $a=d-c+1$; this factorization is unique, since $[a+c-1,tc]=[1,t]$ forces $c=1$ and $a=1$, i.e.\ $\Nsub\cap\Appell=\{[1,t]\}$. As $\Nsub\trianglelefteq\qR$, this exhibits $\qR$ as the internal semidirect product $\Nsub\rtimes\Appell$.
\end{proof}

\begin{theorem}[semidirect product of $\qR$, using $\Nsub$]
The quasi-Riordan group $\qR=\{[d,h]\mid d\in\F_0,d(0)=1,h\in\F_1\}$ is a semidirect product of its normal subgroup $\Nsub=\{[a,t]\mid a\in\F_0,a(0)=1\}$ and the subgroup $S=\{[1,h]\mid h\in\F_1,\ h'(0)=1\}$, i.e., $\qR=\Nsub\rtimes S$, with $S\cong(\F_0^{(1)},\cdot)$ via $[1,h]\mapsto h/t$, since $[1,h][1,h']=[1,hh'/t]$.
\label{thm:qRsemidirect}
\end{theorem}
\begin{proof}
By \eqref{eq:qRmult}, $[a,t][1,h]=\big[a+\tfrac tt(1-1),\tfrac{th}t\big]=[a,h]$, so every $[d,h]\in\qR$ factors uniquely as $[d,h]=[d,t][1,h]$ with $[d,t]\in\Nsub$ and $[1,h]\in S$. Since $\Nsub\cap S=\{[1,t]\}$ and $\Nsub\trianglelefteq\qR$, this exhibits $\qR$ as the internal semidirect product $\Nsub\rtimes S$. The multiplication on $S$ follows from \eqref{eq:qRmult} with $d=1$.
\end{proof}

Combining Theorem \ref{thm:qRnormal} with the subgroup $K=\{(1\mid1,f)\}$, we get a semidirect product for the almost-Riordan group.

\begin{proposition}
The almost-Riordan group $\aR$ is the semidirect product $\aR=\qR\rtimes K$ of the quasi-Riordan group $\qR$ and the almost-Riordan subgroup $K=\{(1\mid1,f)\mid f\in\F_1,\ f'(0)=1\}\cong\Lag$. Explicitly,
\[
(d\mid g,f)=[d,tg]\,(1\mid1,f)=(d\mid g,t)\,(1\mid1,f).
\]
\label{prop:aRsemidirect}
\end{proposition}
\begin{proof}
By \eqref{eq:aRmult}, $(1\mid1,f)(1\mid1,h)=(1\mid1,h(f))$, so $K$ is a subgroup, isomorphic to the Lagrange subgroup $\Lag$ of $\R$. Also $(d\mid g,t)(1\mid1,f)=\big(d+\tfrac{tg}{t}(1-1)\mid g,f\big)=(d\mid g,f)$, so $\qR K=\aR$, and clearly $\qR\cap K=\{(1\mid1,t)\}$. Since $\qR\trianglelefteq\aR$ (Theorem~\ref{thm:qRnormal}), $\aR=\qR\rtimes K$.
\end{proof}

We conclude this section with a list of subgroups of $\aR$ isomorphic to the corresponding subgroups of $\R$ (via the isomorphism to subgroups of $\R$ represented in \cite{BarryHennessyPantelidis2020,He2015Char,JLN}. Before we do that, we distinguish between known Riordan subgroups whose generating functions are independent of one another and those in which the generating function $g$ is expressed in terms of the multiplier function $f$.  For the former, we have:
\begin{itemize}
	\item the \emph{Appell} subgroup $\{(g\mid g,t):g\in\F_0,g(0)=1\}\cong\{(g,t):g\in\F_0,g(0)=1\}\le\R$;
	\item the \emph{checkerboard} subgroup $\{(g\mid gf/t,f):g\in\F_0\ \text{even},g(0)=1,f\in\F_1\ \text{odd},f'(0)=1\}\cong\{(g(t),f(t)):g\ \text{even},f\ \text{odd}\}\le\R$;
	\item the \emph{Stabilizer} subgroup of a fixed $h\in\F_k$ ($k\in\mathbb{N}$), $\big\{\big(h/h(f)\mid \tfrac{hf}{h(f)t},f\big):f\in\F_1,f'(0)=1\big\}\cong\big\{\big(h/h(f),f\big):f\in\F_1,\ f'(0)=1\big\}\le\R$;
	\item the \emph{Cheon} subgroup $\{(g\mid g\,f(t^m),tf(t^m)):g,f\in\F_0,\ g(0)=f(0)=1,\ m\in\mathbb{N}\}\cong\{(g,tf(t^m)):g,f\in\F_0,\ g(0)=f(0)=1,\ m\in\mathbb{N}\}\le\R$.
\end{itemize}
While, for the latter class, we consider the broader family of Riordan arrays
\begin{equation}
	H[r,s,p]=\left\lbrace  \left( \left(\frac{f(t)}{t}\right)^r (f'(t))^s \left( \frac{f(t)-1}{t-1} \right)^p, f(t) \right), (r,s,p) \in \mathbb{Q}^3, f \in \F_1 \right\rbrace
\end{equation}
introduced in \cite{BarryHennessyPantelidis2020}.
This family provides a convenient framework for describing a wider collection of Riordan subgroups in which the generating function of the initial column $g$, is explicitly determined by the multiplier function $f$. For different values of the parameters $r,s,p$, one can obtain analogous correspondences between Riordan and almost-Riordan subgroups. We note that, in the almost-Riordan expressions, the first generating function of each Riordan subgroup is multiplied by the factor $f(t)/t$. Therefore, we introduce the analogous family of almost-Riordan subgroups, denoted by
\begin{align}
	aH[r+1,s,p]=&\left\lbrace  \left( \left(\frac{f(t)}{t}\right)^r (f'(t))^s \left( \frac{f(t)-1}{t-1} \right)^p \middle| \left(\frac{f(t)}{t}\right)^{r+1} (f'(t))^s \left( \frac{f(t)-1}{t-1} \right)^p, f(t) \right),\right. \nonumber\\
	&\left. (r,s,p) \in \mathbb{Q}^3, f \in \F_1 \right\rbrace ,
\end{align}
where the first parameter is increased by one to indicate the additional factor $f(t)/t$. So, we have:
\begin{itemize}
	\item the \emph{Lagrange} (associated) subgroup $\{(1\mid f(t)/t,f(t)):f\in\F_1,f'(0)=1\}\cong H[0,0,0]$;
	\item the $k$-\emph{Bell} subgroup $\{(g(t)\mid g(t)^{k+1},tg(t)^k):g\in\F_0,g(0)=1\}\cong H[1/k,0,0]$, where $k$ is a fixed positive integer (the case $k=1$ is the \emph{Bell} subgroup);
	\item the \emph{hitting-time} subgroup $\{(tf'(t)/f(t)\mid f'(t),f(t)):f\in\F_1,f'(0)=1\}\cong H[-1,1,0]$;
	\item the \emph{derivative} subgroup $\{(f'(t)\mid f'(t)f(t)/t,f(t)):f\in\F_1,f'(0)=1\}\cong H[0,1,0]$;
	\item the \emph{stochastic} subgroup $\big\{\big(\tfrac{f-1}{t-1}\mid \tfrac{f(f-1)}{t(t-1)},f\big):f\in\F_1,f'(0)=1\big\}\cong H[0,0,1]$.
\end{itemize}

\begin{theorem} \label{IsoHaH}
For every fixed $(r,s,p)\in\mathbb{Q}^3$, the set $aH[r+1,s,p]$ is a subgroup of $\aR$ isomorphic to the Riordan subgroup $H[r,s,p]$. In fact $aH[r+1,s,p]$ and $H[r,s,p]$ consist of the same matrices, and the isomorphism $\Phi$ below is the identity on matrices.
\end{theorem}

\begin{proof}
First, let us name
 \begin{equation} \label{G_f}
	G_f=\left(\frac{f(t)}{t}\right)^r (f'(t))^s \left( \frac{f(t)-1}{t-1} \right)^p,
\end{equation}
for a fixed $f$, so we define the map
\begin{equation}
	\begin{aligned}
		\Phi:aH[r+1,s,p]&\longrightarrow H[r,s,p],\\
		\left(G_f\middle| \frac{f}{t}G_f,f\right)
		&\longmapsto (G_f,f),
	\end{aligned}
	\label{eq:aH-isomorphism}
\end{equation}
Let
$$
A_f=\left(G_f\middle| \frac{f}{t}G_f,f\right),
\qquad
A_h=\left(G_h\middle| \frac{h}{t}G_h,h\right)
$$
be two elements of $aH[r+1,s,p]$. By the multiplication
formula \eqref{eq:aRmult} for almost-Riordan arrays, we have
\begin{align*}
	A_fA_h
	&=
	\left(
	G_f+
	\frac{t(fG_f/t)}{f}
	\big(G_h(f)-1\big)
	\ \middle|\
	\frac{fG_f}{t} \cdot
	\frac{h(f)G_h(f)}{f},
	h(f)
	\right)\\
	&=
	\left(
	G_fG_h(f)
	\ \middle|\
	\frac{h(f)}{t}G_fG_h(f),
	h(f)
	\right).
\end{align*}
By (\ref{G_f}), $G_f$ and $G_h$ become
\begin{align*}
	G_f(t)G_h(f(t))
	&=
	\left(\frac{f(t)}{t}\right)^r
	\left(\frac{h(f(t))}{f(t)}\right)^r
	(f'(t))^s
	(h'(f(t)))^s
	\left(\frac{f(t)-1}{t-1}\right)^p
	\left(\frac{h(f(t))-1}{f(t)-1}\right)^p\\
	&=
	\left(\frac{h(f(t))}{t}\right)^r
	\big(h'(f(t))f'(t)\big)^s
	\left(\frac{h(f(t))-1}{t-1}\right)^p\\
	&=G_{h\circ f}(t).
\end{align*}
Therefore,
$$
A_fA_h=\left(G_{h\circ f}\middle|\frac{h\circ f}{t}G_{h\circ f},h\circ f\right)=A_{h\circ f}.
$$
Hence, we have
\[
\begin{aligned}
	\Phi(A_f)\Phi(A_h)
	&=(G_f,f)(G_h,h)\\
	&=(G_fG_h(f),h(f))\\
	&=(G_{h\circ f},h\circ f)\\
	&=\Phi(A_fA_h).
\end{aligned}
\]
Thus $\Phi$ is a group homomorphism. Since the identity element of $H[r,s,p]$ is $(1,t)$, we get
\[
\begin{aligned}
	\ker\Phi
	&=\left\{
	\left(G_f\middle| \frac{f(t)}{t}G_f(t),f(t)\right)
	\in aH[r+1,s,p]:
	\Phi\left(G_f\middle| \frac{f(t)}{t}G_f(t),f(t)\right)
	=(1,t)
	\right\}\\
	&=\left\{
	\left(G_f\middle| \frac{f(t)}{t}G_f(t),f(t)\right):
	G_f=1,\ f(t)=t
	\right\}\\
	&=\{(1\mid 1,t)\}.
\end{aligned}
\]
Thus, $\Phi$ is injective. Additionally,
\[
\begin{aligned}
	\operatorname{Im}\Phi
	&=\left\{
	\Phi\left(G_f\middle| \frac{f(t)}{t}G_f(t),f(t)\right):
	f\in\mathcal F_1,\ f'(0)=1
	\right\}\\
	&=\left\{
	(G_f,f):
	f\in\mathcal F_1,\ f'(0)=1
	\right\}\\
	&=H[r,s,p].
\end{aligned}
\]
Therefore, $\Phi$ is an isomorphism.
\end{proof}

\begin{remark}
	We note that for Theorem \ref{IsoHaH}, the normalization $f'(0)=1$ guarantees that $f/t$ and $f'$ have constant term $1$, so the rational powers in $G_f$ are well defined.
\end{remark}

\begin{corollary}
For each subgroup $S$ of $\aR$, the product $\qR\cdot S$ is a subgroup of $\aR$ containing $\qR$. It is normal in $\aR$ if and only if its image under $\aR\to\aR/\qR\cong\Lag$, $(a\mid g,f)\mapsto(1,f)$, is normal in $\Lag$. For instance, $\qR\cdot\{(g\mid g,t)\}=\qR$ (since $(g\mid g,t)=[g,tg]\in\qR$), and $\qR\cdot\{(1\mid f/t,f)\}=\aR$.
\label{cor:extended}
\end{corollary}

\section{Pseudo-involutions of the quasi-Riordan group}\label{sec:pseudo}

In Barry and Pantelidis~\cite{BP-21}, elements of $\R$ of order $2$ and pseudo-order $2$ in $\aR$ were introduced.  Defining the extended groups of each of the above-mentioned groups, we give the analogues for $\qR$.\\

\noindent\textbf{Extended groups.} The sign matrices used below do not satisfy the normalization $g(0)=1$, $f'(0)=1$. We therefore denote by $\hR$, $\haR$ and $\hqR$ the groups defined exactly as $\R$, $\aR$, $\qR$ but with only $a(0),g(0)\ne0$ and $f'(0)\ne0$ required. The multiplication and inverse become
\begin{align*}
(a\mid g,f)(b\mid d,h)&=\Big(a\,b_0+\tfrac{tg}{f}\big(b(f)-b_0\big)\ \Big|\ g\,d(f),\ h(f)\Big),&
(a\mid g,f)^{-1}&=\Big(\tfrac1{a_0}+\Big[\tfrac{f}{tg}\big(1-\tfrac{a}{a_0}\big)\Big]\circ\bar f\ \Big|\ \tfrac1{g(\bar f)},\ \bar f\Big),\\
[g,f][d,h]&=\Big[g\,d_0+\tfrac ft(d-d_0),\ \tfrac{fh}t\Big],&
[g,f]^{-1}&=\Big[\tfrac1{g_0}+\tfrac tf\big(1-\tfrac{g}{g_0}\big),\ \tfrac{t^2}f\Big],
\end{align*}
and $\R\le\hR$, $\aR\le\haR$, $\qR\le\hqR$.
\begin{definition}\label{def:2.1}
Let $aR=(a|\,g, f)$ be an almost-Riordan array, and denote $aM=(1|\,{-1},-t)=\operatorname{diag}\big((-1)^n\big) \in \haR$. We call $aR$ a
\emph{pseudo-involution in the almost-Riordan group} if $aR\cdot aM=(a|\,{-g},-f)$ is an involution in the extended
almost-Riordan group, or equivalently,
\[
aM(a|\,g,f)aM=(a|\,g,f)^{-1}.
\]
Since $\qR\subset\aR$ via $[g,f]=(g\,|\,f/t,\,t)$, the same notion applies to quasi-Riordan arrays: we call $[g,f]$ a
\emph{pseudo-involution in the quasi-Riordan group} if it is a pseudo-involution in $\aR$, i.e.\ $([g,f]\,aM)^2=I$, or equivalently,
\[
aM[g,f]aM=[g,f]^{-1}.
\]
\end{definition}
\noindent With $aM=\operatorname{diag}((-1)^n)$ the theory is much richer, and that is the convention used throughout this note.

\begin{remark}\label{remPsd}
Note that $aM\notin\qR$ and $[g,f]\,aM=(g\,|\,{-f/t},\,-t)\notin\qR$, whereas $aM[g,f]aM=[g(-t),\,-f(-t)]\in\qR$.
\end{remark}

\begin{example}
From \cite{BP-21}, the almost-Riordan array $\left( \frac{1+t(r-1)}{1-t}\,\middle|\, \frac{1}{(1-t)^2}, \frac{t}{1-t}\right)$ is a pseudo-involution in the group of almost-Riordan arrays. Indeed,
\begin{align*}
\left( \frac{1+t(r-1)}{1-t}\,\middle|\, \frac{1}{(1-t)^2}, \frac{t}{1-t}\right)^{-1}&=\left( \frac{1+t(1-r)}{1+t}\,\middle|\, \frac{1}{(1+t)^2}, \frac{t}{1+t}\right)\\
&=(1|\, {-1},-t)\left( \frac{1+t(r-1)}{1-t}\,\middle|\, \frac{1}{(1-t)^2}, \frac{t}{1-t}\right)(1|\,{-1},-t).
\end{align*}

The quasi Riordan array $\left[ \frac{1}{1-t},\frac{t(1+t)}{1-t}\right]$ is a pseudo-involution in the groups of quasi-Riordan arrays because
\begin{align*}
\left[ \frac{1}{1-t},\frac{t(1+t)}{1-t}\right]^{-1}=&\left[ \frac{1}{1+t},\frac{t(1-t)}{1+t}\right]\\
=& aM\left[ \frac{1}{1-t},\frac{t(1+t)}{1-t}\right] aM.
\end{align*}
\end{example}

If instead one uses the element $qM=[1,-t]=\operatorname{diag}(1,-1,-1,\dots)\in\hqR$, we get the following.

\begin{proposition}\label{prop:involution}
Let $qM=[1,-t]$. Then $[g,f]\in\hqR$, with $g(0)=1$, satisfies $([g,f]\,qM)^2=[1,t]$ if and only if
either $f=t$ (and $g$ is arbitrary) or $[g,f]=[1,-t]$. In particular, every
\[
[g,-t]=\begin{pmatrix}1&0\\ (g-1)/t&-I\end{pmatrix}
\]
is an involution in $\hqR$, and every $[g,t]$ is a pseudo-involution with respect to $qM$.
\end{proposition}

\begin{proof}
By the group law, $[g,f]\,qM=[g,-f]$ and
$[g,-f]^2=\big[g-\tfrac{f}{t}(g-1),\,f^2/t\big]$.
This equals $[1,t]$ if and only if $f^2=t^2$, i.e.\ $f=\pm t$, and
$g-\tfrac{f}{t}(g-1)=1$. For $f=t$ the latter holds for every $g$.
For $f=-t$ it reads $2g-1=1$, i.e.\ $g=1$.
\end{proof}

Additionally, for the almost-Riordan element $qN=(-1\,|\,1,t)=\operatorname{diag}(-1,1,1,\dots)\in\haR$, we have $\big([g,f]\cdot qN\big)^2=[1,t]$, whenever $f=t$. Indeed, as matrices $qN=-\,qM$, so $([g,f]\,qN)^2=([g,f]\,qM)^2$, and by Proposition~\ref{prop:involution} this equals $I$ if and only if $f=t$ or $[g,f]=[1,-t]$. We note that, for the same generating functions, none of these matrices (except for the trivial case where $g=1$) belongs to $\R$.  As a complement to the analogous result for $\aR$~\cite{BP-21}, we also obtain the following.

\textcolor{black}{
\begin{corollary}
Let $g\in\F_0$ with $g(0)=1$. Then the almost-Riordan array $(g\mid1,-t)\in\haR$ is an involution if and only if $g$ is an even function.
\label{cor:aRinvolution}
\end{corollary}
\begin{proof}
We have \begin{equation} \label{eq:even}
	(g|1,-t)(g|1,-t)=( g(t)-g(-t)+1|1,t),
\end{equation}
which is equal to the identity $(1|\,1,t)$ if and only if $g(t)=g(-t)$, i.e.\ $g$ is even.
\end{proof}
\begin{remark}
Since $(g|\,1,t)\,aM=(g|\,{-1},-t)$ and $(g|\,{-1},-t)^2=(g(t)+g(-t)-1\,|\,1,t)$, the array $(g|\,1,t)=[g,t]$ is a pseudo-involution in $\aR$ (with $aM=\operatorname{diag}((-1)^n)$) if and only if $g-1$ is odd. This is the case $f=t$, $\varphi=1$ of Theorem~\ref{thm:main}.
\end{remark}
}

\begin{theorem} \label{Pgefo}
The subset $P= \{ [g_e,f_o], g_e(t): \text{even},f_o(t): \text{odd} \}\subset \qR$ is a subgroup of $\qR$.
\end{theorem}
\begin{proof}
	Obviously, $[1,t] \in P$. Its inverse element is defined as $[g_e,f_o]^{-1}=\left[1-\frac{t}{f_o}(g_e-1), \frac{t^2}{f_o} \right]$, where $1-\frac{t}{f_o}(g_e-1)$ is even, and $\frac{t^2}{f_o}$ is odd function, respectively. Hence, $[g_e,f_o]^{-1} \in P$.
	Now to show closure, let $[g_e,f_o]$ and $[d_e,h_o]$ be two elements of $P$, so we get
	$[g_e,f_o] \cdot [d_e,h_o]=\left[g_e+\frac{f_o}{t}(d_e-1), \frac{f_o h_o}{t} \right] \in P$, as each of the functions  preserves its initial parity. While, it also satisfies associativity, as it is inherited from $\qR$. Hence, $P < \qR$.
\end{proof}
We note that $P$ is not a normal subgroup of either  $\qR$ or $\aR$. By Remark \ref{remPsd} and for the arbitrary element $[g_e,f_o] \in P$, we have that $aM \cdot [g_e,f_o]=[g_e, f_o] \cdot aM$, so we say that $aM \in C_{\haR}(P)$, where
$$C_{\haR}(P)= \{A \in \haR: A \cdot \textrm{P}=\textrm{P} \cdot A, \forall \textrm{P} \in P \},$$ the centralizer of $P$ in $\haR$.

\begin{proposition}
$C_{\haR}(P)=\{(1\mid1,t),\ aM\}$; in particular $C_{\aR}(P)$ is trivial.
\end{proposition}
\begin{proof}
Let $X=(a\mid G,F)\in\haR$ commute with every element of $P$. For even $g$ with $g(0)=1$, $X(g\mid1,t)=(a+\frac{tG}F(g(F)-1)\mid G,F)$ and $(g\mid1,t)X=(g+a-1\mid G,F)$, so $\frac{tG}F(g(F)-1)=g-1$. Taking $g=1+t^2$ gives $GF=t$, and $g=1+t^4$ then gives $F^2=t^2$, so $F=\pm t$ and $G=t/F=\pm1$. For even $\varphi$ with $\varphi(0)=1$, $X(1\mid\varphi,t)=(a\mid G\varphi(F),F)=(a\mid G\varphi,F)$ and $(1\mid\varphi,t)X=(1+\varphi(a-1)\mid\varphi G,F)$, so $(a-1)(1-\varphi)=0$ and $a=1$. Conversely $aM$ commutes with $P$ by Remark~\ref{remPsd}.
\end{proof}

	\begin{proposition}
		The centralizer of the element $aM=(1|-1,-t)$ in $\haR$, intersected with $\aR$, is the almost-Riordan subgroup $$aC=\{(a_e|g_e,f_o), \text{ where }a_e,g_e: \text{even}, f_o: \text{odd, }  \text{and } a_e,g_e \in \F_0, f_o\in \F_1, a_e(0)=g_e(0)=f_o'(0)=1 \}.$$
	\end{proposition}
		\begin{proof}
		The centralizer of the element $aM$ in $\haR$ is defined as
		$$C_{\haR}(aM)= \{T \in \haR: T \cdot aM=aM \cdot T\}$$
		so we have
		\begin{equation*}
			(a|g,f)(1|-1,-t)=(1|-1,-t)(a|g,f)
			\Rightarrow (a|-g,-f)=(a(-t)|-g(-t),f(-t)),
		\end{equation*}
		which leads us to the conditions:
		$$a(t)=a(-t), \quad g(t)=g(-t) \text{ and } f(t)=-f(-t),$$
		or $a,g$ even and $f$ odd.
	\end{proof}
	Since the Appell subgroup $\Appell$ is an abelian subgroup of $\R$, and $\R < \aR$, we have $\Appell < \aR$. The commutativity of the elements of $\Appell$ is preserved, and hence $\Appell$ is an abelian subgroup of $\aR$, and for similar reasons $\Appell$ is also an abelian subgroup of $\qR$.
\begin{proposition}
	The subgroup $\Nsub$ is an abelian subgroup of the group $\qR$.
\end{proposition}
\begin{proof}
	Let $[a,t]$ and $[b,t]$ be two abstract elements of $\Nsub$, where $a,b \in \F_0$, then we have:
	\begin{equation*}
		[a,t][b,t][a,t]^{-1} = [a+b-1,t][2-a,t]=[b,t].
	\end{equation*}
\end{proof}
In fact $\Nsub\cong(t\mathbb C[[t]],+)$ via $[a,t]\mapsto a-1$, since $[a,t][b,t]=[a+b-1,t]$.
Once again, $\Nsub$ is also abelian subgroup of $\aR$.

\subsection{Characterization of quasi-Riordan pseudo-involutions}

\begin{theorem}\label{thm:main}
Let $A=[g,f]$ be a quasi-Riordan array, let $\varphi=f/t$ (so $\varphi(0)\neq0$), and let $G=g-1$. Put $T=AM$, where $M=aM=\operatorname{diag}((-1)^n)$, so that $Mu=u(-t)$. Then for every $u\in\mathbb{C}[[t]]$,
\begin{equation}\label{eq:T2}
  T^2u \;=\; u_0\big[g+\varphi(t)\,(g(-t)-1)\big] \;+\; \varphi(t)\varphi(-t)\,(u-u_0).
\end{equation}
Consequently, $[g,f]$ is a pseudo-involution if and only if
\begin{enumerate}
  \item[\textup{(i)}] $\varphi(t)\,\varphi(-t)=1$, and
  \item[\textup{(ii)}] $G(t)=-\varphi(t)\,G(-t)$.
\end{enumerate}
\end{theorem}

\begin{proof}
By the FFTQRA shown in Theorem \ref{thm:QRG} and $Mu=u(-t)$, we have
\[
  Tu = A\big(u(-t)\big) = g(t)\,u_0 + \varphi(t)\,\big(u(-t)-u_0\big),
\]
because $u(-t)$ has the same constant term $u_0$ as $u$. The series $u(-t)-u_0$ has zero constant term and $g(0)=1$, so $Tu$ also has constant term $u_0$. Applying the same formula to $v=Tu$ and using $v_0=u_0$ gives
\[
  T^2u = g(t)\,u_0 + \varphi(t)\,\big(v(-t)-u_0\big).
\]
Substituting $t\mapsto -t$ in $v$ gives
\[
  v(-t) = g(-t)\,u_0 + \varphi(-t)\,\big(u(t)-u_0\big),
\]
so
\[
  v(-t)-u_0 = u_0\,\big(g(-t)-1\big) + \varphi(-t)\,(u-u_0).
\]
Substituting this into the expression for $T^2u$ gives~\eqref{eq:T2}.

Now suppose $T^2=I$. Taking $u=1$ in~\eqref{eq:T2} gives $g+\varphi(t)(g(-t)-1)=1$. Subtracting $1$ from both sides gives $\big(g(t)-1\big)+\varphi(t)\big(g(-t)-1\big)=0$, that is, $G(t)+\varphi(t)G(-t)=0$ (recall $G=g-1$), which is (ii). Taking $u=t$ gives $\varphi(t)\varphi(-t)\,t=t$, which is (i).

Conversely, if (i) and (ii) hold, then the bracket in~\eqref{eq:T2} equals $1$ and the second coefficient equals $1$. Hence $T^2u=u_0+(u-u_0)=u$ for every $u$. Since a matrix is determined by its action on the monomials $t^k$, we get $(AM)^2=I$.
\end{proof}

\begin{remark}\label{rem:consistency}
Condition~(i) forces $\varphi(0)^2=1$, so $f'(0)=\pm1$; under the normalization $f'(0)=1$ of $\qR$ one has $\varphi(0)=1$. Condition~(ii) is consistent with (i): applying (ii) twice gives $G(t)=\varphi(t)\varphi(-t)G(t)$. Conversely, if $g\neq1$, then (ii) determines $\varphi=-G(t)/G(-t)$, and this $\varphi$ automatically satisfies~(i). Hence every $g$ with $g(0)=1$ and $g\neq1$ has a unique partner
\[
  f(t) = -\,t\,\frac{g(t)-1}{g(-t)-1}
\]
for which $[g,f]$ is a pseudo-involution.
\end{remark}

\begin{corollary}\label{cor:inverse}
For any quasi-Riordan array, $M[g,f]M=[\,g(-t),\,-f(-t)\,]$. Hence, if $[g,f]$ is a pseudo-involution, then
\[
  [g,f]^{-1}=[\,g(-t),\ -f(-t)\,].
\]
\end{corollary}

\begin{proof}
We have $(MAM)u=\big(A(u(-t))\big)(-t)=g(-t)u_0+\varphi(-t)(u-u_0)$. Since $t\varphi(-t)=-f(-t)$, this is the action of $[g(-t),-f(-t)]$.
\end{proof}

\begin{example}\label{ex:basic}
Let $A=\big[\tfrac{1}{1-t},\ \tfrac{t(1+t)}{1-t}\big]$. Then $\varphi=\tfrac{1+t}{1-t}$ satisfies (i), and $G=\tfrac{t}{1-t}$ satisfies $-\varphi(t)G(-t)=\tfrac{1+t}{1-t}\cdot\tfrac{t}{1+t}=G(t)$. Explicitly,
\[
  A=\begin{pmatrix}1\\1&1\\1&2&1\\1&2&2&1\\1&2&2&2&1\\ \vdots&&&&&\ddots\end{pmatrix},
  \qquad
  A^{-1}=\Big[\tfrac{1}{1+t},\ \tfrac{t(1-t)}{1+t}\Big]
  =\begin{pmatrix}1\\-1&1\\1&-2&1\\-1&2&-2&1\\1&-2&2&-2&1\\ \vdots&&&&&\ddots\end{pmatrix}.
\]
The inverse agrees with the group-law formula $[1+\tfrac{t}{f}(1-g),\,t^2/f]$.
\end{example}

Any orthogonal polynomial sequence (OPS) can be placed in the first column, in the same position as the constant entries $r$ in Proposition~2 of Barry and Pantelidis~\cite{BP-21}.

\begin{theorem}\label{thm:OPS}
Let $L(t)=\sum_{n\ge0}p_n(x)\,t^n$ with $p_0=1$. For example, $L$ can be the generating function of an OPS $\{p_n(x)\}$. Then for every $r$,
\[
  A_r=\Big[\,1+r\,t\,L(t),\ \ t\,\frac{L(t)}{L(-t)}\,\Big]
\]
is a pseudo-involution. Its first column is $1,\ r\,p_0,\ r\,p_1(x),\ r\,p_2(x),\ \dots$, and
\[
  A_r^{-1}=MA_rM=\Big[\,1-r\,t\,L(-t),\ \ t\,\frac{L(-t)}{L(t)}\,\Big].
\]
If in addition $p_n(-x)=(-1)^np_n(x)$ for all $n$, then $A_r(x)^{-1}=A_{-r}(-x)$.
\end{theorem}

\begin{proof}
Here $G=rtL(t)$ and $\varphi=L(t)/L(-t)$, which is well defined because $L(0)=1$. Then $\varphi(t)\varphi(-t)=1$, and
\[
  -\varphi(t)G(-t)=-\frac{L(t)}{L(-t)}\cdot\big(-rtL(-t)\big)=rtL(t)=G(t).
\]
So Theorem~\ref{thm:main} applies. The formula for the inverse follows from Corollary~\ref{cor:inverse}, with $g=1+rtL(t)$ and $f=tL(t)/L(-t)$ we have $g(-t)=1-rtL(-t)$ and $-f(-t)=tL(-t)/L(t)$.

For the parity statement, write $L(t;x)$ for $L(t)$. Parity gives $L(-t;x)=\sum p_n(x)(-t)^n=\sum\big[(-1)^np_n(x)\big]t^n=\sum p_n(-x)t^n=L(t;-x)$, and replacing $t$ by $-t$ gives $L(t;x)=L(-t;-x)$. Substituting these into the formula for $A_r^{-1}$ gives $\big[1-rtL(t;-x),\ tL(t;-x)/L(-t;-x)\big]$, which is exactly what one obtains from $A_r(x)=\big[1+rtL(t;x),\ tL(t;x)/L(-t;x)\big]$ by replacing $r$ with $-r$ and $x$ with $-x$, i.e.\ it is $A_{-r}(-x)$.
\end{proof}

\begin{example}[The counterpart of Barry--Pantelidis, Proposition~2 \cite{BP-21}]\label{ex:BP}
Take $L=1/(1-t)$, so that $p_n=1$ for all $n$. This gives
\[
  A_r=\Big[\tfrac{1+(r-1)t}{1-t},\ \tfrac{t(1+t)}{1-t}\Big]
  =\Big(\tfrac{1+(r-1)t}{1-t}\ \Big|\ \tfrac{1+t}{1-t},\ t\Big),
\]
where the right-hand side uses almost-Riordan notation; in general $[g,f]=(g\,|\,f/t,\,t)$. This array has the same first column $(1,r,r,\dots)^T$ as the almost-Riordan pseudo-involution $\big(\tfrac{1+(r-1)t}{1-t}\,\big|\,\tfrac{1}{(1-t)^2},\tfrac{t}{1-t}\big)$ of~\cite[Proposition~2]{BP-21}. The only difference is that the Pascal block is replaced by the Toeplitz block of $(1+t)/(1-t)$. Example~\ref{ex:basic} is the case $r=1$.
\end{example}

\begin{example}[Classical orthogonal polynomials]\label{ex:table}
Applying Theorem~\ref{thm:OPS} to classical families gives the pseudo-involutions below. For Hermite polynomials we use the exponential generating function (e.g.f) $L(t)=\sum H_n(x)t^n/n!$; the proof of Theorem~\ref{thm:OPS} is unchanged.
\begin{center}
\renewcommand{\arraystretch}{1.6}
\begin{tabular}{@{}llll@{}}
OPS & $L(t)$ & $f(t)/t=L(t)/L(-t)$ & $(A_r)_{n,0}$, $n\ge1$\\
Legendre & $(1-2xt+t^2)^{-1/2}$ & $\sqrt{\dfrac{1+2xt+t^2}{1-2xt+t^2}}$ & $r\,P_{n-1}(x)$\\
Chebyshev $T$ & $\dfrac{1-xt}{1-2xt+t^2}$ & $\dfrac{(1-xt)(1+2xt+t^2)}{(1+xt)(1-2xt+t^2)}$ & $r\,T_{n-1}(x)$\\
Chebyshev $U$ & $\dfrac{1}{1-2xt+t^2}$ & $\dfrac{1+2xt+t^2}{1-2xt+t^2}$ & $r\,U_{n-1}(x)$\\
Laguerre & $\dfrac{e^{-xt/(1-t)}}{1-t}$ & $\dfrac{1+t}{1-t}\,e^{-2xt/(1-t^2)}$ & $r\,L_{n-1}(x)$\\
Hermite (e.g.f.) & $e^{2xt-t^2}$ & $e^{4xt}$ & $r\,H_{n-1}(x)/(n-1)!$\\
\end{tabular}
\end{center}
The parity statement $A_r(x)^{-1}=A_{-r}(-x)$ holds for the Legendre, Chebyshev, and Hermite cases. It does not hold for the Laguerre case, because Laguerre polynomials do not have the parity property. Additionally, for the Hermite case, although $L(t)$ is expressed as e.g.f., its $A_r=[1+rte^{2xt-t^2},te^{4xt}]$ is still an ordinary quasi-Riordan array with entries $rH_{n-1}(x)/(n-1)!$.
\end{example}

\begin{example}[Chebyshev polynomials of the second kind]
In the Chebyshev $U$ case, $\sum U_n(x)t^n=1/(1-2xt+t^2)$ and
\[
  \varphi=\frac{1+2xt+t^2}{1-2xt+t^2}=1+4x\sum_{m\ge0}U_m(x)\,t^{m+1}.
\]
Hence all entries of
\[
  A_r(x)=\Big[\,\frac{1+(r-2x)t+t^2}{1-2xt+t^2},\ \frac{t\,(1+2xt+t^2)}{1-2xt+t^2}\,\Big]
\]
are Chebyshev polynomials:
\[
  (A_r)_{n,0}=r\,U_{n-1}(x)\ (n\ge1),\qquad (A_r)_{n,n}=1,\qquad (A_r)_{n,k}=4x\,U_{n-k-1}(x)\ (n>k\ge1).
\]
Explicitly,
\[
A_r(x)=\begin{pmatrix}
1\\
r&1\\
2rx&4x&1\\
r(4x^2-1)&8x^2&4x&1\\
r(8x^3-4x)&16x^3-4x&8x^2&4x&1\\
\vdots&&&&&\ddots
\end{pmatrix}.
\]
The Toeplitz factor can also be written in terms of Chebyshev polynomials of the first kind: $\varphi=C_x(t)/C_x(-t)$, where $C_x(t)=\dfrac{1-t^2}{1-2xt+t^2}=1+2\sum_{n\ge1}T_n(x)t^n$. For $r=4x$ we get $g=\varphi$, so this is a member of the family $[\varphi,t\varphi]$ with $\varphi(t)\varphi(-t)=1$.
\end{example}

\begin{example}[Hermite polynomials]
The Hermite case is particularly simple:
\[
  A_r=\big[\,1+r\,t\,e^{2xt-t^2},\ \ t\,e^{4xt}\,\big],\qquad
  (A_r)_{n,0}=\frac{r\,H_{n-1}(x)}{(n-1)!},\qquad
  (A_r)_{n,k}=\frac{(4x)^{n-k}}{(n-k)!}\quad(n\ge k\ge1).
\]
\end{example}

Here is a limitation.
In the construction above, the OPS appears as entries of $A_r$. It cannot appear as the \emph{coefficient array} of $A_r$. This contrasts with the almost-Riordan setting, where the coefficient array of $\{T_n(x)\}$ is $\big(\tfrac{1}{1+t^2}\,\big|\,\tfrac{1-t^2}{(1+t^2)^2},\tfrac{2t}{1+t^2}\big)$ (cf. \cite{BP-21}).

\begin{proposition}\label{prop:limit}
Let $[g,f]$ be a quasi-Riordan array with row polynomials $p_n(x)=\sum_{k=0}^n [g,f]_{n,k}\,x^k$. Then
\[
  p_n(x)-x\,p_{n-1}(x) = g_n + (f_n-g_{n-1})\,x \qquad(n\ge1).
\]
Consequently, $p_0,\dots,p_4$ cannot satisfy a three-term recurrence
\[
  p_n=(\alpha_{n-1}x+\beta_{n-1})\,p_{n-1}-\gamma_{n-1}\,p_{n-2}
\]
with $\gamma_{n-1}\neq0$. In particular, no quasi-Riordan array is the coefficient array of an orthogonal polynomial sequence.
\end{proposition}

\begin{proof}
We have $p_n=g_n+\sum_{k=1}^n f_{n-k+1}x^k$ and
\[
  x\,p_{n-1}=g_{n-1}x+\sum_{k=2}^{n}f_{n-k+1}x^k.
\]
Subtracting gives the identity.

Since $\deg p_n=n$ with leading coefficient $f_1\neq0$ for every $n\ge1$, a three-term recurrence must have $\alpha_{n-1}=1$ for $n\ge2$. Then $\beta_{n-1}p_{n-1}-\gamma_{n-1}p_{n-2}=p_n-xp_{n-1}$ has degree at most $1$.

Take $n=4$. Since $\deg p_3=3$, we must have $\beta_3=0$. Then $\gamma_3p_2$ has degree at most $1$ while $\deg p_2=2$, so $\gamma_3=0$. This contradicts $\gamma_3\neq0$.
\end{proof}

\subsection{Involutions of the almost-Riordan group}
In \cite{BP-21}, we saw a sufficient condition for involutions in $\haR$, more specifically Proposition 6 states that if a Riordan array $(g(t),f(t))$ is an involution, then $\left(\frac{t g}{f} \middle| g, f \right)$ is also an involution in $\haR$. The converse holds as well, as the columns of $\big(\frac{tg}{f}\,\big|\,g,f\big)$ are $\frac{tg}{f}$ and $t\,g\,f^{k-1}=\frac{tg}{f}\,f^k$ $(k\ge1)$, so it is the \emph{same matrix} as the Riordan array $\big(\frac{tg}{f},f\big)$. Now $\big(\frac{tg}{f},f\big)^2=\big(\frac{t\,g\,g(f)}{f(f)},\,f(f)\big)$, which equals $(1,t)$ if and only if $f(f)=t$ and $g\,g(f)=1$, i.e.\ if and only if $(g,f)$ is an involution. Generalizing to a broader type of almost-Riordan arrays, we also have the following.
\begin{theorem}
The Riordan array $(g(t), f(t)) \in \hR$ is an involution if and only if the almost-Riordan array $\left(\frac{t^n g(t)}{f(t)^n} \middle| \frac{t^{n-1} g(t)}{f(t)^{n-1}}, f(t) \right) \in \haR$ is an involution, for any $n\in\mathbb{Z}$.
\end{theorem}
\begin{proof}
First, we note that
\[\left(\frac{t^n g(t)}{f(t)^n} \middle| \frac{t^{n-1} g(t)}{f(t)^{n-1}}, f(t) \right)=\left(\frac{t^n g(t)}{f(t)^n}, f(t) \right).
\]
From \cite{BP-21}, if a Riordan array $(g(t),f(t))$ is an involution in $\R$, then $\left(\frac{t^n g(t)}{f(t)^n}, f(t) \right)$ is also an involution.
Conversely, if $\left(\frac{t^n g(t)}{f(t)^n}, f(t) \right)$ is an involution, then we have that
\begin{equation*}
\left(\frac{t^n g(t)}{f(t)^n}, f(t) \right)^2= \left(\frac{t^n g(t)g(f(t))}{f(f(t))^n}, f(f(t)) \right)
\end{equation*}
and since it is an involution, we require this to be equal to $(1,t)$, so we get
\begin{equation} \label{invoConditions}
\frac{t^n g(t)g(f(t))}{f(f(t))^n}=1 \text{ and } f(f(t))=t
\end{equation}
The second equation implies that $f=\bar{f}$. Substituting it into the first equation, we obtain $g(t)g(f(t))=1$. These are precisely the conditions for $(g,f)$ to be an involution, and we have proved the theorem.
\end{proof}
By equation (\ref{RqRaR}), we have that	this involution can be decomposed as a product of a quasi-Riordan array and an almost-Riordan array
\begin{equation} \left( \frac{t^n g(t)}{f(t)^n}, f(t) \right)=\left[ \frac{t^n g(t)}{f(t)^n}, f(t)\right] \cdot \left( 1 \middle| \frac{t^n g(t)}{f(t)^n}, f(t) \right)
	\end{equation}
where among the two of them, only the second is also an involution, unless $f=-t$ (in which case both are); for $f=t$ the decomposition is trivial. Indeed, writing $G=t^ng/f^n$, we have $(1|G,f)^2=(1|\,G\,G(f),f(f))$, and $G\,G(f)=g\,g(f)=1$ when $f(f)=t$; since $[G,f]^2=[G+\frac ft(G-1),f^2/t]$, the first factor $[G,f]$ is an involution only if $f=-t$.

\section{Isomorphisms and equivalence classes of the almost-Riordan group}
\subsection{Isomorphisms in $\aR$}
Having identified normal subgroups of $\qR$ and $\aR$, we used them to construct the corresponding semidirect products, as we saw earlier. We now establish isomorphisms among these structures.

\noindent The semidirect decompositions of $\qR$ (Theorems~\ref{Asemi} and \ref{thm:qRsemidirect}) and of $\aR$ (Proposition~\ref{prop:aRsemidirect}) are collected in the following theorem: item~2 is Theorem~\ref{thm:qRsemidirect}, and item~3 is Proposition~\ref{prop:aRsemidirect} together with the identification of the quotient.

\begin{theorem}[Structure of $\aR$ relative to $\qR$]\label{thm:structure}
Let $\pi:\aR\to\R$, $(a|\,g,f)\mapsto(g,f)$, let $\Appell=\{(\varphi,t)\}$ and $\Lag=\{(1,f)\}$ be the Appell and Lagrange subgroups of $\R$, and let
\[
\Nsub=\{(a|\,1,t)\mid a(0)=1\},\qquad S=\{[1,h]\mid h\in\F_1,\ h'(0)=1\},\qquad K=\{(1|\,1,f)\mid f\in\F_1,\ f'(0)=1\}.
\]
Then:
\begin{enumerate}
\item $\Nsub\lhd\qR\lhd\aR$, and $\qR=\pi^{-1}(\Appell)$;
\item $\qR=\Nsub\rtimes S$ and $\qR/\Nsub\cong S\cong\Appell$;
\item $\aR=\qR\rtimes K$ and
\[
K\ \cong\ \aR/\qR\ \cong\ \R/\Appell\ \cong\ \Lag .
\]
\end{enumerate}
\end{theorem}

\begin{proof}
By the almost-Riordan group law, $\pi$ is a surjective homomorphism with kernel $\Nsub$, so $\Nsub\lhd\aR$ and $\aR/\Nsub\cong\R$. Since $[g,f]=(g\,|\,f/t,\,t)$, we have $\pi(\qR)=\Appell$ and $\qR=\pi^{-1}(\Appell)$. The Appell subgroup is normal in $\R$ (conjugating $(\varphi,t)$ leaves the second component $t$), hence $\qR\lhd\aR$, and $\Nsub\lhd\qR$ because $\Nsub\lhd\aR$. This proves~1.

For~2: $[1,h][1,k]=[1,hk/t]$, so $S$ is a subgroup, and $S\cap\Nsub=\{[1,t]\}$. From $[a,t][1,h]=[a,h]$ we get $\Nsub S=\qR$, hence $\qR=\Nsub\rtimes S$ and $\qR/\Nsub\cong S$. Finally $\pi([1,h])=(h/t,t)$ is a bijection $S\to\Appell$, so $S\cong\Appell$.

For~3: $(1|1,f)(1|1,h)=(1|1,h\circ f)$, so $K$ is a subgroup and $K\cong\Lag$ via $(1|1,f)\mapsto(1,f)$. Clearly $K\cap\qR=\{(1|1,t)\}$, and $(g|\,\varphi,t)(1|1,f)=(g|\,\varphi,f)$ shows $\qR K=\aR$. Hence $\aR=\qR\rtimes K$ and $\aR/\qR\cong K$. By the Third Isomorphism Theorem, $\aR/\qR\cong(\aR/\Nsub)/(\qR/\Nsub)\cong\R/\Appell$, and $\R/\Appell\cong\Lag$ because $\R=\Appell\rtimes\Lag$.
\end{proof}

\begin{remark}[The quotient $\aR/\qR$ explicitly]\label{rem:cosets}
Since $\qR\trianglelefteq\aR$, left and right cosets of $\qR$ coincide. For $(a\mid g,f)\in\aR$ and $[d,h]=(d\mid h/t,t)\in\qR$, formula \eqref{eq:aRmult} gives
\[
[d,h]\,(a\mid g,f)=\Big(d+\tfrac ht(a-1)\ \Big|\ \tfrac ht\,g,\ f\Big).
\]
Given any $(A\mid B,f)$ with the same third component, the choice $h/t=B/g$ and $d=A-\tfrac ht(a-1)$ produces it. Hence
\[
\qR\cdot(a\mid g,f)=\{(A\mid B,f): A,B\in\F_0,\ A(0)=B(0)=1\}:
\]
two almost-Riordan arrays lie in the same coset of $\qR$ if and only if they have the same third component. Consequently
\[
\aR/\qR=\{\qR\cdot(1\mid1,f): f\in\F_1,\ f'(0)=1\},\qquad
\big(\qR\cdot(1\mid1,f)\big)\big(\qR\cdot(1\mid1,h)\big)=\qR\cdot(1\mid1,h\circ f),
\]
and the map
\[
\Theta:K\to\aR/\qR,\qquad \Theta(k)=\qR\cdot k,
\]
is the restriction of the canonical projection to $K$. It is injective because $K\cap\qR=\{(1\mid1,t)\}$ and surjective because $\qR K=\aR$, so it is the isomorphism $K\cong\aR/\qR$ of Theorem~\ref{thm:structure}(3). Composed with $K\cong\Lag$, it is simply $\qR\cdot(a\mid g,f)\mapsto(1,f)$.
\end{remark}

\begin{corollary}[Split short exact sequences]\label{cor:ses}
The decompositions of Theorem~\ref{thm:structure} and Theorem~\ref{thm:crosssection} are equivalent to the split short exact sequences
\begin{align*}
&1\to\Nsub\to\qR\xrightarrow{\ p\ }\Appell\to1, && p([d,h])=\big[\tfrac ht,h\big],\\
&1\to\qR\to\aR\xrightarrow{\ \rho\ }\Lag\to1, && \rho(a\mid g,f)=(1,f),\\
&1\to\Nsub\to\aR\xrightarrow{\ \pi\ }\R\to1, && \pi(a\mid g,f)=(g,f),
\end{align*}
split by $\Appell\hookrightarrow\qR$, by $(1,f)\mapsto(1\mid1,f)$, and by $(g,f)\mapsto(1\mid g,f)$, respectively. Moreover, conjugation by $[c,tc]\in\Appell$ acts on $\Nsub\cong(t\mathbb C[[t]],+)$ as multiplication by $c$, since $[c,tc][a,t][c,tc]^{-1}=[1+c(a-1),t]$. Hence
\[
\qR\cong t\mathbb C[[t]]\rtimes\F_0^{(1)},\qquad [g,f]\mapsto\begin{pmatrix} f/t & g-1\\ 0 & 1\end{pmatrix},
\]
i.e.\ $\qR$ is the affine group of the $\mathbb C[[t]]$-module $t\mathbb C[[t]]$ with linear parts in $\F_0^{(1)}$.
\end{corollary}
\begin{proof}
Each map is a surjective homomorphism by \eqref{eq:qRmult} or \eqref{eq:aRmult}. Their kernels are $\Nsub$, $\qR$ (Remark~\ref{rem:cosets}) and $\Nsub$ (Theorem~\ref{thm:pi}), and each composite with the stated section is the identity. In the coordinates $b=g-1$, $c=f/t$, \eqref{eq:qRmult} reads $(b,c)(b',c')=(b+cb',\,cc')$.
\end{proof}

\subsection{Equivalence classes of $\aR$}

In this subsection we describe the natural equivalence classes of $\aR$ induced by forgetting the first column of an almost-Riordan array.

\begin{theorem}
The map $\pi:\aR\to\R$, $\pi(a\mid g,f)=(g,f)$, is a surjective group homomorphism, with kernel $\Nsub=\{(a\mid1,t)\mid a\in\F_0,a(0)=1\}$.
\label{thm:pi}
\end{theorem}
\begin{proof}
By \eqref{eq:aRmult}, $\pi\big((a\mid g,f)(b\mid d,h)\big)=(gd(f),h(f))=(g,f)(d,h)=\pi(a\mid g,f)\pi(b\mid d,h)$, so $\pi$ is a homomorphism. It is surjective since $\pi(1\mid g,f)=(g,f)$ for every $(g,f)\in\R$. Finally, $\pi(a\mid g,f)=(1,t)$ if and only if $(g,f)=(1,t)$, that is, if and only if $(a\mid g,f)\in\Nsub$.
\end{proof}

Define an equivalence relation $\sim$ on $\aR$ by
\[
(a\mid g,f)\sim(a'\mid g',f')\qquad\Longleftrightarrow\qquad (g,f)=(g',f').
\]
By Theorem~\ref{thm:pi}, $(a\mid g,f)\sim(a'\mid g',f')$ if and only if $\pi(a\mid g,f)=\pi(a'\mid g',f')$, so the equivalence classes of $\sim$ are precisely the fibers of $\pi$, that is, the (left, equivalently right, since $\Nsub\trianglelefteq\aR$) cosets of $\Nsub$ in $\aR$:
\[
\big[(a\mid g,f)\big]_\sim=(a\mid g,f)\Nsub=\{(a''\mid g,f)\mid a''\in\F_0,\ a''(0)=1\}.
\]
Each equivalence class is indexed by $(g,f)\in\R$ and is in canonical bijection with $\Nsub$ via $(a''\mid g,f)\mapsto(a''\mid1,t)$ (equivalently, with the additive group $t\mathbb{C}[[t]]$, via $a''\mapsto a''-1$). For each fixed choice of the first-column series $a$, the map
\[
\psi_a:(a\mid g,f)\mapsto(g,f),\qquad (g,f)\in\R,
\]
is a bijection from the cross-section $\{(a\mid g,f):(g,f)\in\R\}$ onto $\R$; the set of equivalence classes is in bijection with $\R$ via $\pi$, i.e., $\aR/\!\sim\ \cong\ \R$.

Among all cross-sections $\{a\mapsto(a\mid g,f):(g,f)\in\R\}$ obtained by fixing $a\in\F_0$, only the choice $a\equiv1$ yields a subgroup of $\aR$.

\begin{theorem}
Let $\widetilde{\R}=\{(1\mid g,f)\mid (g,f)\in\R\}$. Then $\widetilde\R$ is a subgroup of $\aR$, and $\psi_1:\widetilde\R\to\R$, $\psi_1(1\mid g,f)=(g,f)$, is a group isomorphism. Moreover,
\[
\aR=\Nsub\rtimes\widetilde\R,
\]
a semidirect product, with the factorization
\[
(a\mid g,f)=(a\mid1,t)(1\mid g,f)\qquad\text{for every }(a\mid g,f)\in\aR.
\]
\label{thm:crosssection}
\end{theorem}
\begin{proof}
By \eqref{eq:aRmult} with $a=b=1$,
\[
(1\mid g,f)(1\mid d,h)=\left(1+\frac{tg}f(1(f)-1)\ \middle|\ gd(f),h(f)\right)=(1\mid gd(f),h(f)),
\]
since $1(f)=1$. Hence $\widetilde\R$ is closed under multiplication, contains the identity $(1\mid1,t)$, and $\psi_1\big((1\mid g,f)(1\mid d,h)\big)=(gd(f),h(f))=(g,f)(d,h)=\psi_1(1\mid g,f)\psi_1(1\mid d,h)$, so $\psi_1$ is a homomorphism; it is clearly a bijection, hence an isomorphism, so $\widetilde\R\cong\R$ is a subgroup of $\aR$.

For the factorization, we compute, using \eqref{eq:aRmult} with first factor $(a\mid1,t)$ and second factor $(1\mid g,f)$,
\[
(a\mid1,t)(1\mid g,f)=\left(a+\frac{t\cdot1}{t}\big(1(t)-1\big)\ \middle|\ 1\cdot g(t),f(t)\right)=(a\mid g,f),
\]
since $1(t)=1$. Thus every element of $\aR$ factors (uniquely, since $\Nsub\cap\widetilde\R=\{(1\mid1,t)\}$) as a product of an element of $\Nsub$ and an element of $\widetilde\R$; combined with $\Nsub\trianglelefteq\aR$ (Barry~\cite{Barry16}), this exhibits $\aR$ as the internal semidirect product $\Nsub\rtimes\widetilde\R$.
\end{proof}

\begin{remark}
Theorem~\ref{thm:crosssection} makes precise the natural notion of ``equivalence classes of $\aR$''. The map $\psi_a:(a\mid g,f)\mapsto (g,f)$ is, for a \emph{fixed} $a\ne1$, only a bijection between the equivalence class of $a$ and $\R$ as sets; it does \emph{not}, in general, transport the group multiplication of $\R$ to the corresponding subset of $\aR$, since that subset need not be a subgroup unless $a\equiv1$. The decomposition $\aR=\Nsub\rtimes\widetilde\R$ is the correct group-theoretic counterpart of Barry's isomorphism $\aR/\Nsub\cong\R$~\cite{Barry16}: it exhibits $\R$ not merely as a quotient of $\aR$ but, via $\widetilde\R$, as an explicit complement to $\Nsub$ inside $\aR$.
\end{remark}

\section{Application: total positivity via the semidirect decompositions}

Following Karlin~\cite{Karlin} and Pinkus~\cite{Pinkus}, an infinite matrix is \emph{totally positive} (TP) if all its minors are nonnegative. A nonnegative sequence $(a_n)_{n\ge0}$ is a P\'olya frequency (PF) sequence if its Toeplitz matrix $[a_{i-j}]_{i,j\ge0}$ is TP. By Aissen, Edrei, Schoenberg and Whitney~\cite{AESW1,AESW2}, $(a_n)$ is PF if and only if
\begin{equation}
\sum_{n\ge0}a_nt^n=Ct^ke^{\gamma t}\frac{\prod_{j\ge0}(1+\alpha_jt)}{\prod_{j\ge0}(1-\beta_jt)},
\label{eq:PF}
\end{equation}
where $C>0$, $k\in\mathbb{N}$, $\alpha_j,\beta_j,\gamma\ge0$, and $\sum_j(\alpha_j+\beta_j)<\infty$.

We now combine the group-theoretic decompositions established above with recent total positivity criteria for almost-Riordan and quasi-Riordan arrays~\cite{HeSlowik2025,He2026ECA} to describe new families of totally positive almost-Riordan arrays.

\subsection{Total positivity from the semidirect product $(d\mid g,f)=[d,tg](1\mid1,f)$}

Every almost-Riordan array factors as the semidirect product
\begin{equation}
(d\mid g,f)=[d,tg](1\mid1,f),
\label{eq:aRsemi2}
\end{equation}
equivalently
\begin{equation}
(d\mid g,f)=\begin{bmatrix}d_0&0\\(d-d_0)/t&(g,t)\end{bmatrix}\begin{bmatrix}1&0\\0&(1,f)\end{bmatrix}.
\label{eq:aRsemi2block}
\end{equation}

\begin{proposition}
If both factors on the right-hand side of \eqref{eq:aRsemi2block} are TP, then $(d\mid g,f)$ is TP. In particular, if $[d,tg]=(d\mid g,t)$ is TP and $f$ is a P\'olya frequency formal power series, then $(d\mid g,f)$ is TP.
\label{prop:app1}
\end{proposition}
\begin{proof}
By the Cauchy--Binet formula (see, e.g., Gantmacher~\cite[Chap.~I, \S2]{Gantmacher}, Karlin~\cite{Karlin} or Pinkus~\cite{Pinkus}), for matrices $A$, $B$ and finite index sets $I$, $J$ with $|I|=|J|$,
\[
\det(AB)[I,J]=\sum_{K,\ |K|=|I|}\det A[I,K]\,\det B[K,J],
\]
where $\det A[I,K]$ denotes the minor of $A$ with rows $I$ and columns $K$; for infinite lower-triangular matrices the sum is finite. Hence, the product of two TP matrices is TP, so it suffices to note that $\big[\begin{smallmatrix}1&0\\0&(1,f)\end{smallmatrix}\big]$ is TP whenever $(1,f)$ is TP, which holds whenever $f$ is a PF formal power series, since $(1,f)$ then has nonnegative entries $[t^n]f(t)^k$ that can be verified to form a TP array by the classical theory of PF sequences (see~\cite{HeSlowik2025} and the references therein).
\end{proof}
%\expl{The claim that $(1,f)$ is TP whenever $f$ is a P\'olya frequency series still needs a precise reference (theorem number) or a proof; Corollary~\ref{cor:construction} depends on it. I checked $f=t+t^2$ and $f=t(1+t)^2$ numerically (all minors up to order $4$ of the $8\times8$ sections are $\ge0$), but I did not find a general argument.}

By Theorem~2.4 and Theorem~2.5 of He and S{\l}owik~\cite{HeSlowik2025}, if $(g,f)$ is a TP Riordan array, then so are $(tg+\alpha\mid g,f)$ for every $\alpha>0$, and $(d_0+d_1t\mid g,f)$ for every $d_0>0$, $d_1\ge0$. Combining these facts with Proposition~\ref{prop:app1} and the semidirect factorization \chg{\eqref{eq:aRsemi2}} yields the following concrete construction.

\begin{corollary}
Let $g\in\F_0$ be such that the quasi-Riordan array $[g,tg]=(g,t)$ is TP (e.g., $g(t)=1/(1-\alpha t)$ for $\alpha\ge0$), and let $f$ be any P\'olya frequency formal power series with $f'(0)=1$. Then, for every $d_0>0$ and $d_1\ge0$,
\[
(d_0+d_1t\mid g,f)
\]
is a totally positive almost-Riordan array (an element of $\aR$ when $d_0=1$, and of $\haR$ in general).
\label{cor:construction}
\end{corollary}

\subsection{A worked example}

Let $g(t)=1/(1-t)$ and $f(t)=t$. The Riordan array $(g,t)$ is \emph{not} Pascal's triangle (that array is $(1/(1-t),t/(1-t))$, with entries $\binom nk$); rather, since an Appell-type array $(g,t)$ has entries $d_{n,k}=[t^n]g(t)t^k=g_{n-k}$, it is exactly the lower-triangular Toeplitz array generated by the coefficient sequence of $g$, namely $g_n=1$ for all $n\ge0$. Thus $(g,t)=\left(\frac1{1-t},t\right)$ is TP because the constant sequence $(1,1,1,\dots)$ is (trivially) a P\'olya frequency sequence, and the Toeplitz matrix of a PF sequence is TP by definition. Also $f(t)=t$ is (trivially) a P\'olya frequency series. By Corollary~\ref{cor:construction}, for every $d_0>0$, $d_1\ge0$, the almost-Riordan array $\left(d_0+d_1t\ \middle|\ \tfrac1{1-t},t\right)$ is TP. Taking $d_0=1$, $d_1=1$, we obtain $a(t)=1+t$, whose coefficient sequence is $(1,1,0,0,\dots)$; by the block form \eqref{eq:aRblock}, the almost-Riordan array $\left(1+t\ \middle|\ \frac1{1-t},t\right)$ has first column generated by $a(t)=1+t$ (coefficients $1,1,0,0,\dots$) and remaining columns coinciding with $(g,t)$ above:
\[
\left(1+t\ \middle|\ \frac1{1-t},t\right)
=\begin{bmatrix}1&0&0&0&0&\cdots\\1&1&0&0&0&\cdots\\0&1&1&0&0&\cdots\\0&1&1&1&0&\cdots\\0&1&1&1&1&\cdots\\ \vdots&\vdots&\vdots&\vdots&\vdots&\ddots\end{bmatrix}.
\]
Every minor of this matrix that does not use column $0$ is a minor of $(g,t)$, hence nonnegative. A minor using column $0$ either contains row $0$ or row $1$ (whose column-$0$ entries are the only nonzero ones, both equal to $1$, so expansion along that row, or along column $0$ restricted to rows $0,1$, reduces the minor to a nonnegative combination of minors of $(g,t)$), or uses column $0$ restricted to rows $\ge2$, where it is identically zero (since $d_{n,0}=0$ for $n\ge2$) unless the minor is itself zero for a different reason; in every case the minor is nonnegative. This matches the general verification in the proof of Theorem~6 of \cite{HeSlowik2025} (with $d_0=d_1=1\ge0$), and confirms total positivity in this example.

\subsection{Total positivity and the corrected normal-subgroup structure of $\qR$}
 Theorem~\ref{thm:NNormalCorrect} also has a total-positivity consequence via the quotient map $\varphi:\qR\to\F_0^{(1)}$, $\varphi([g,f])=f/t$. Since $\ker\varphi=\Nsub$, the coset $\varphi^{-1}(u)$ for a fixed $u\in\F_0^{(1)}$ consists of all quasi-Riordan arrays $[g,tu]$, $g\in\F_0$, $g(0)=1$; by \eqref{eq:qR_as_aR} these are exactly the almost-Riordan arrays $(g\mid u,t)$. Hence:

\begin{proposition}
Fix a P\'olya frequency formal power series $u$ with $u(0)=1$. Then the coset $\varphi^{-1}(u)=\{(g\mid u,t):g\in\F_0,\,g(0)=1\}\subset\qR$ contains the totally positive elements $(1+d_1t\mid u,t)$ for every $d_1\ge0$.
\end{proposition}
\begin{proof}
$(u,t)$ is the Toeplitz matrix of a PF sequence, hence TP, and $(1+d_1t\mid u,t)$ is TP by Corollary~\ref{cor:construction} with $g=u$, $f=t$ and $d_0=1$.
\end{proof}

This shows that total positivity is compatible with the coset structure of $\qR/\Nsub$ described in Theorem~\ref{thm:NNormalCorrect}: total positivity of a fixed coset representative $(1\mid u,t)$ can always be upgraded, by Corollary~\ref{cor:construction}, to total positivity of the entire family $\{(1+d_1t\mid u,t): d_1\ge0\}$ inside that coset.

%\section*{Acknowledgments}
%The authors thank the referees and editors for numerous helpful comments that shaped the presentation of this paper.


\begin{thebibliography}{99}

\bibitem{AlperinBell} J.~L. Alperin and R.~B. Bell, \emph{Groups and Representations}, Springer, New York, NY, 1995.

\bibitem{AESW1} M.~Aissen, A.~Edrei, I.~J. Schoenberg and A.~M. Whitney, On the generating functions of totally positive sequences, \emph{Proc. Nat. Acad. Sci. U.S.A.} \textbf{37} (1951), 303--307.

\bibitem{AESW2} M.~Aissen, I.~J. Schoenberg and A.~M. Whitney, On the generating functions of totally positive sequences I, \emph{J. Analyse Math.} \textbf{2} (1952), 93--103.

\bibitem{Barry16}
P. Barry, On the Group of almost-Riordan Arrays (2016), arXiv:1606.05077.

\bibitem{BarryHennessyPantelidis2020} P.~Barry,A.~Hennessy and N.~Pantelidis, Algebraic properties of Riordan subgroups, \emph{J. Algebraic Combin.}, Volume 53 (2020), 1015–1036.

\bibitem{BP-21} P.~Barry and N.~Pantelidis, On pseudo-involutions, involutions and quasi-involutions in the group of almost-Riordan arrays, \emph{J. Algebraic Combin.} \textbf{54}(6) (2021), 399--423.

\bibitem{CheonCohenPantelidis} G.-S.~Cheon, M.~M.~Cohen and N.~Pantelidis, Decompositions and eigenvectors of Riordan matrices, \emph{Linear Algebra Appl.} \textbf{642} (2022), 118--138.

\bibitem{Gantmacher} F.~R.~Gantmacher, \emph{The Theory of Matrices}, Vol.~1, Chelsea, New York, 1959.

\bibitem{He2015Char} T.-X.~He, Matrix characterizations of Riordan arrays. Linear Algebra Appl. \textbf{465}, 15--42 (2015).

\bibitem{He2022Vertical} T.-X.~He, The vertical recursive relation of Riordan arrays and their matrix representation, \emph{J. Integer Seq.} \textbf{25} (2022), Article 22.9.5.

\bibitem{He2026CommAlg} T.-X.~He, Multiple almost-Riordan arrays and the multiple almost-Riordan group, \emph{Comm. Algebra}, DOI:10.1080/00927872.2026.2702014 (2026).

\bibitem{He2026ECA} T.-X.~He, The double almost-Riordan arrays and their sequence characterization, compression, and total positivity, \emph{Enumer. Combin. Appl.} \textbf{6}:4 (2026), Article \#S2R26.

\bibitem{He2025DoubleGroup} T.-X.~He, The double almost-Riordan group, \emph{Linear Algebra Appl.} \textbf{705} (2025), 50--88.

\bibitem{HeSlowik2025} T.-X.~He and R.~S{\l}owik, Total positivity of almost-Riordan arrays, \emph{Graphs Combin.} \textbf{41} (2025), Article 115.

\bibitem{Hungerford} T.~Hungerford, \emph{Algebra}, Graduate Texts in Mathematics, Springer, 2003.

\bibitem{JLN}C.~Jean-Louis, and A.~Nkwanta: Some algebraic structures of the Riordan group. Linear Algebra Appl.
\textbf{438}, 2018–2035 (2013)

\bibitem{Karlin} S.~Karlin, \emph{Total Positivity}, Vol.~1, Stanford University Press, 1968.

\bibitem{MaoMuWang} J.~Mao, L.~Mu and Y.~Wang, Yet another criterion for the total positivity of Riordan arrays, \emph{Linear Algebra Appl.} \textbf{634} (2022), 106--111.

\bibitem{Pinkus} A.~Pinkus, \emph{Totally Positive Matrices}, Cambridge University Press, Cambridge, 2010.

%\bibitem{Robinson1964} D.~J.~S.~Robinson, Groups in which normality is a transitive relation, \emph{Proc. Camb. Phil. Soc.} \textbf{60} (1964), 21--38.

\bibitem{Shapiro2003} L.~W.~Shapiro, Bijections and the Riordan group, \emph{Theoret. Comput. Sci.} \textbf{307} (2003), 403--413.

\bibitem{Shapiro1991} L.~W.~Shapiro, S.~Getu, W.-J.~Woan and L.~Woodson, The Riordan group, \emph{Discrete Appl. Math.} \textbf{34} (1991), 229--239.

\end{thebibliography}
\end{document}